\documentclass[11pt,a4paper]{amsart}
\usepackage{amsmath,amssymb}
\usepackage{xcolor}

\PassOptionsToPackage{hyphens}{url}
\usepackage[colorlinks=true,allcolors=blue]{hyperref}
\AtBeginDocument{%
  \NewCommandCopy{\originalcite}{\cite}%
  \RenewDocumentCommand{\cite}{o m}{%
    \textcolor{blue}{\IfNoValueTF{#1}{\originalcite{#2}}{\originalcite[#1]{#2}}}}%
  \NewCommandCopy{\originaleqref}{\eqref}%
  \RenewDocumentCommand{\eqref}{m}{\textcolor{blue}{\originaleqref{#1}}}%
}
\newtheorem{theorem}{Theorem}[section]
\newtheorem{lemma}[theorem]{Lemma}
\newtheorem{proposition}[theorem]{Proposition}
\newtheorem{corollary}[theorem]{Corollary}
\newtheorem{remark}[theorem]{Remark}
\newtheorem*{question}{Question}
\numberwithin{equation}{section}
\newcommand{\D}{\mathbb D}
\newcommand{\N}{\mathbb N_0}
\newcommand{\C}{\mathbb C}
\DeclareMathOperator{\ran}{ran}
\DeclareMathOperator{\spanof}{span}

\title{Finite rank Toeplitz products on polyanalytic Bergman spaces}
\author{Jie Qin}
\address{School of Mathematics and Statistics, Chongqing Technology and Business University, Chongqing 400067, China}
\email{qinjie24520@163.com}
\author{Youqi Liu}
\address{School of Mathematics and Statistics, Chongqing Technology and Business University, Chongqing 400067, China}
\email{yqliu2021@163.com}
\author{Sui Huang}
\address{School of Mathematical Sciences, Chongqing Normal University,\newline Chongqing 401331, China}
\email{huangsui2@163.com}

\date{}

\begin{document}

\begin{abstract}
Let $n$ be a positive integer and let $T_f$ and $T_g$ be the Toeplitz operators with bounded symbols $f$ and $g$ on the $n$-analytic Bergman space of the unit disk. We prove that if one symbol has a finite angular Fourier expansion, then $T_fT_g$ has finite rank if and only if $f$ or $g$ vanishes almost everywhere. This class includes radial symbols (the case in which only the zeroth angular Fourier coefficient is nonzero) and, more generally, quasihomogeneous symbols of degree $m\in\mathbb Z$ (the case in which exactly one angular Fourier coefficient is nonzero). The radial case answers questions of \v{C}u\v{c}kovi\'c and Le and of Zhang, Yang and Lu. Our approach combines the analysis of Mellin moment determinants with the angular-subspace decomposition of polyanalytic Bergman spaces. For symbols with a single angular frequency, we establish suitable range properties of the associated Toeplitz operators by exploiting the sparsity of the exceptional degree set. For symbols with finitely many angular frequencies, we develop a finite-band recurrence based on the angular-subspace decomposition to obtain the required finite-rank conclusion.
\end{abstract}
\maketitle

\section{Introduction}
\enlargethispage{3pt}

Let $\D$ be the unit disk in $\C$ and let $dA(z)=dx\,dy/\pi$ be normalized area measure, where $z=x+\mathrm{i}y$. In polar coordinates $z=re^{\mathrm{i}\theta}$, it has the representation
\[
  dA(z)=\frac{1}{\pi}r\,dr\,d\theta,
  \qquad 0\le r<1,\quad 0\le\theta<2\pi,
\]
so that, for every integrable function $F$ on $\D$,
\[
  \int_{\D}F(z)\,dA(z)
  =\frac{1}{\pi}\int_0^1\int_0^{2\pi}
     F(re^{\mathrm{i}\theta})\,r\,d\theta\,dr.
\]
Write $\partial/\partial\bar z=\tfrac12(\partial/\partial x+\mathrm{i}\,\partial/\partial y)$. For a positive integer $n$, a function $h\in C^n(\D)$ is called $n$-analytic if it satisfies the generalized Cauchy--Riemann equation $\partial^n h/\partial\bar z^{\,n}=0$. As recalled by \v{C}u\v{c}kovi\'c and Le \cite[p. 961]{cl}, this is equivalent to the existence of analytic functions $h_0,\ldots,h_{n-1}$ on $\D$ such that
\begin{equation}\label{E7}
 h(z)=h_0(z)+h_1(z)\bar z+\cdots+h_{n-1}(z)\bar z^{\,n-1},
 \qquad z\in\D.
\end{equation}

We write $L^p(\D)=L^p(\D,dA)$ for $1\le p\le\infty$ and use the inner product $\langle h,u\rangle=\int_\D h\overline u\,dA$ on $L^2(\D)$. We denote by $A^2_n=A^2_n(\D)$ the space of square-integrable $n$-analytic functions on $\D$. Equivalently, $A^2_n$ is the closed subspace of $L^2(\D)$ whose elements satisfy the same differential equation in the sense of distributions. For $n=1$ this gives the analytic Bergman space. With $n$ fixed, let $P$ be the orthogonal projection from $L^2(\D)$ onto $A^2_n$. Each $f\in L^\infty(\D)$ defines a bounded Toeplitz operator $T_f$ on $A^2_n$ by $T_fh=P(fh)$ for $h\in A^2_n$.

On the Hardy space $H^2$ of the unit disk, Brown and Halmos \cite[Corollary 1 to Theorem 8]{bh} showed that a product of two Toeplitz operators with bounded symbols on the unit circle can vanish only if one of the symbols is zero almost everywhere. Aleman and Vukoti\'c \cite{av} proved the same conclusion for any finite number of factors. On $A^2_1$ the symbols are functions on the disk itself. The corresponding zero-product problem asks whether $T_fT_g=0$ forces $f=0$ or $g=0$ almost everywhere for arbitrary $f,g\in L^\infty(\D)$. Ahern and \v{C}u\v{c}kovi\'c studied this question in \cite{acill}. They obtained an affirmative answer when both symbols are harmonic \cite{acjfa}.

In polar coordinates $z=re^{\mathrm{i}\theta}$, a bounded radial symbol depends only on $r=|z|$ almost everywhere. More generally, for $m\in\mathbb Z$ a bounded symbol $g$ is \emph{quasihomogeneous of degree $m$} if $g(re^{\mathrm{i}\theta})=e^{\mathrm{i}m\theta}\varphi(r)$ almost everywhere for some $\varphi\in L^\infty(0,1)$ with respect to Lebesgue measure \cite[Definition 5.1]{lsz}. The symbols of degree zero are precisely the radial symbols. For a general $g\in L^\infty(\D)$, its angular Fourier coefficient of degree $m$ is the radial function given for almost every $r\in(0,1)$ by
$$
 g_m(r)=\frac{1}{2\pi}\int_0^{2\pi}g(re^{\mathrm{i}\theta})e^{-\mathrm{i}m\theta}\,d\theta.
$$
The angular Fourier expansion is finite if only finitely many $g_m$ are nonzero. When $g$ is quasihomogeneous of degree $m$, $T_g$ on $A^2_1$ sends each analytic monomial $z^k$ to a scalar multiple of $z^{k+m}$ when $k+m\ge0$ and to zero otherwise. Using this action, \v{C}u\v{c}kovi\'c and Louhichi \cite[Theorem 2]{coul} proved that, on the analytic Bergman space $A^2_1(\D)$, a finite product of Toeplitz operators with bounded quasihomogeneous symbols has finite rank only if at least one of the symbols vanishes almost everywhere. Le \cite[Theorem 3.3 and Remark 3.4]{le} proved the same implication when all but at most one of the symbols are quasihomogeneous.

Passing from $A^2_1$ to $A^2_n$ changes the role of radiality. For each integer $k$, let $E_k$ be the angular subspace of frequency $k$ in $A^2_n$, consisting of those $h$ for which $h(e^{\mathrm{i}\theta}\cdot)=e^{\mathrm{i}k\theta}h$ in $L^2(\D)$ for every $\theta\in\mathbb R$. For $k\ge0$, $E_k$ has basis $z^k,z^k|z|^2,\ldots,z^k|z|^{2(n-1)}$. A radial Toeplitz operator preserves this subspace. Its restriction is described by an $n\times n$ matrix, which reduces to a single moment up to normalization when $n=1$. Barrera-Castel\'an, Maximenko and Ramos-Vazquez \cite[Proposition 8.5]{bmr} gave the matrix representation on weighted polyanalytic Bergman spaces. In the unweighted case, \v{C}u\v{c}kovi\'c and Le \cite[Corollary 4.7]{cl} proved that for $1\le n\le25$ and bounded harmonic symbols $u,v$, finite rank of $T_uT_v$ forces $u$ or $v$ to vanish. For a radial symbol paired with an arbitrary bounded function, they posed the following problem.

\begin{question}[\v{C}u\v{c}kovi\'c and Le, {\cite[Section 5, Question 3]{cl}}]
Suppose that $f,g\in L^\infty(\D)$ and at least one of them is radial. If $T_fT_g=0$ on $A^2_n$, must one of the symbols vanish almost everywhere? Does the same conclusion follow if $T_fT_g$ has finite rank?
\end{question}

For $n=2$, Zhang, Yang and Lu \cite[Theorem 14]{zyl} proved that $T_fT_g=0$ implies $f=0$ when the right symbol $g$ is radial and satisfies the following moment condition. Writing $g(re^{\mathrm{i}\theta})=\varphi(r)$ almost everywhere, they require the Mellin transform $\widehat g(s)=\int_0^1\varphi(r)r^{s-1}\,dr$, defined for $s>0$, to satisfy
$$
 \widehat g(2j)\widehat g(2j+4)\ne\widehat g(2j+2)^2
 \qquad (j=1,2,\ldots).
$$
They asked whether the zero-product conclusion holds for $n\ge3$ with a bounded radial right symbol \cite[Question 18]{zyl}. Wang, Shi, Zhang and Wei \cite[Theorem 4 and Corollary 1]{wszw} subsequently settled both parts of the question of \v{C}u\v{c}kovi\'c and Le at order two, allowing one quasihomogeneous symbol and any bounded partner. Their result holds for the measures $(1+\alpha)(1-|z|^2)^\alpha dA(z)$ with $\alpha>-1$, including $dA$ at $\alpha=0$.

Earlier work on symbols with several angular frequencies imposes different restrictions on the two factors. On the analytic Bergman space of the disk, Louhichi, Rao and Yousef \cite[Proposition 1]{lry} treated zero products with one arbitrary bounded symbol and a right symbol whose highest angular frequency is a positive integer, under a nonvanishing condition on the sufficiently high moments of its highest Fourier coefficient. Le \cite[Theorem 2.1]{le} allowed an arbitrary integer as the highest frequency and obtained a finite rank conclusion under the corresponding moment condition. On bounded Reinhardt domains, \v{C}u\v{c}kovi\'c, Huo and \c{S}ahuto\u{g}lu \cite{chs} proved a zero-product theorem for finite products in which every symbol is a finite sum of quasihomogeneous functions. At order two, Wang, Shi, Zhang and Wei \cite[Theorem 3]{wszw} treated zero products when the angular frequencies of both symbols are bounded on the same side. On the unweighted space $A^2_n$ we allow one arbitrary bounded symbol at every order $n$. We assume only that the other symbol has a finite angular Fourier expansion, or equivalently, that it is a finite sum of quasihomogeneous symbols.

\begin{theorem}\label{T2}
Let $n\ge1$ and $f,g\in L^\infty(\D)$. Suppose that at least one of $f$ and $g$ is a finite sum of quasihomogeneous symbols. Then $T_fT_g$ has finite rank on $A^2_n$ if and only if one of the symbols vanishes almost everywhere.
\end{theorem}

The radial case of Theorem \ref{T2} answers both parts of the question of \v{C}u\v{c}kovi\'c and Le. For $n\ge3$ and $g$ radial, it also answers the zero-product question of Zhang, Yang and Lu \cite[Question 18]{zyl}.

\begin{corollary}\label{C1}
Let $n\ge1$ and suppose that $f,g\in L^\infty(\D)$, with at least one of them radial. The following are equivalent.
\renewcommand{\theenumi}{(\roman{enumi})}
\renewcommand{\labelenumi}{\textup{\theenumi}}
\begin{enumerate}
\item $T_fT_g=0$ on $A^2_n$.
\item\label{C1-finite} $T_fT_g$ has finite rank on $A^2_n$.
\item\label{C1-symbol} One of $f$ and $g$ vanishes almost everywhere on $\D$.
\end{enumerate}
\end{corollary}

\begin{proof}
A zero product has rank zero, and Theorem \ref{T2} gives \ref{C1-finite} $\Rightarrow$ \ref{C1-symbol} since a radial symbol is quasihomogeneous of degree zero. If either symbol vanishes, its Toeplitz operator is zero.
\end{proof}

For a nonzero quasihomogeneous symbol, Lemma \ref{L1} controls the zeros of a determinant of radial moments. In Proposition \ref{P1}, the entries of the moment matrix are the pairings of the images of basis vectors with the basis vectors of the output subspace. Outside a set $S$ of output degrees with $\sum_{k\in S}(k+1)^{-1}<\infty$, the operator maps onto the entire output subspace, so its range contains $z^k$ for every nonnegative $k\notin S$. This range inclusion allows us to apply Theorem~\ref{TLe} in the proof of Theorem \ref{T1}.

For several angular frequencies the monomial range argument no longer applies directly. After taking adjoints if necessary, suppose that $f$ has finite angular expansion. In each angular equation for $T_fT_g$, it is the lowest frequency of $f$ that gives the coefficient of the input component of highest degree. Outside the exceptional degrees of Proposition \ref{P1}, this coefficient is invertible. Finite rank then lets us choose a polynomial $w$ in the kernel of $T_fT_g$ for which a prescribed initial string of components of $T_gw$ vanishes. The angular equations extend this vanishing to the row degrees of a shifted moment minor of $g$. The shifts can be chosen in a set with divergent reciprocal sum, so the Blaschke condition recovers the unshifted minor. This bounds the rank of the full polynomial moment form, to which Theorem~\ref{TLe} applies with $\mathcal S=\varnothing$.

The finite-rank criterion for moment forms used in this paper is Le's
refinement of Luecking's theorem. We recall it in a form that covers both
the full polynomial space and the monomial subspaces arising in our
proofs.

Let $\mathcal P=\mathbb C[z]$ denote the space of analytic polynomials. If
$\mu$ is a complex regular Borel measure with compact support in $\mathbb C$,
we associate with it the moment form
\[
  \mathcal B_\mu(p,\overline q)
  =\int_{\mathbb C}p(z)\overline{q(z)}\,d\mu(z),
  \qquad p,q\in\mathcal P.
\]
The rank of this form means the dimension of the range of the linear map
from $\mathcal P$ into the algebraic dual of $\overline{\mathcal P}$ that
it induces.

\begin{theorem}[Le's refinement of Luecking's theorem {\cite[Theorem 3.1]{le}}]
\label{TLe}
Let $\mathcal S\subseteq\N$ satisfy
\[
  \sum_{s\in\mathcal S}\frac{1}{s+1}<\infty,
\]
and let $\mathcal N$ be the subspace of $\mathcal P$ spanned by
\[
  \{z^k:k\in\N\setminus\mathcal S\}.
\]
Put $\overline{\mathcal N}=\{\overline q:q\in\mathcal N\}$. Let $\mu$ be
a complex regular Borel measure with compact support in $\mathbb C$, and
consider the moment form restricted to $\mathcal N$:
\[
  \mathcal B_\mu^{\mathcal N}(p,\overline q)
  =\int_{\mathbb C}p(z)\overline{q(z)}\,d\mu(z),
  \qquad p,q\in\mathcal N.
\]
If $\mathcal B_\mu^{\mathcal N}$ has finite rank, then $\mu$ is supported
on a finite set.
\end{theorem}

Taking $\mathcal S=\varnothing$ in Theorem~\ref{TLe}, we recover
Luecking's finite-rank theorem \cite[Section 5, Theorem A]{luecking}:
finite rank of $\mathcal B_\mu$ on the full polynomial space implies
that $\mu$ is supported on a finite set, and conversely. In either
case, if $\mu$ is absolutely continuous with respect to planar Lebesgue
measure, the finite-rank condition forces $\mu=0$.

We use Theorem~\ref{TLe} with a possibly nonempty exceptional set
$\mathcal S$ in the quasihomogeneous case, where Proposition~\ref{P1}
provides the required monomial range inclusion. For symbols with several
angular frequencies, the finite-band recurrence and the Blaschke
condition yield finite rank of the full polynomial moment form; thus
only the special case $\mathcal S=\varnothing$ is needed. The main
step in both arguments is to pass from finite rank of the Toeplitz
product to finite rank of the appropriate moment form.

\section{Determinants of radial moments}

We begin by recalling the notions of moments and moment matrices used
in this section. For $v\in L^\infty(0,1)$, its $k$-th moment is
\[
  \mu_k(v)=\int_0^1 v(t)t^k\,dt,
  \qquad k\in\N:=\{0,1,2,\ldots\}.
\]
More generally, for $\operatorname{Re}s>0$ we use the Mellin-type moment
\[
  M_v(s)=\int_0^1v(t)t^s\,dt,
  \qquad t^s=\exp(s\log t).
\]
For $d\ge1$, the associated $d\times d$ moment matrix is
\[
  H_{v,d}(s)=\big[M_v(s+i+j)\big]_{i,j=0}^{d-1}.
\]
This is a Hankel matrix, since each entry depends only on the sum
$i+j$. For real $s>0$, it represents the moment pairing
\[
  (p,q)\longmapsto
  \int_0^1 t^s p(t)\overline{q(t)}\,v(t)\,dt,
  \qquad \deg p,\deg q<d,
\]
in the monomial basis $1,t,\ldots,t^{d-1}$. Thus, its determinant
measures the nondegeneracy of this finite-dimensional pairing. We set
\begin{equation}\label{E1}
 D_d(s)=\det\big[M_v(s+i+j)\big]_{i,j=0}^{d-1}.
\end{equation}
If $v$ is nonnegative and nonzero, the moment matrix at a positive real $s$ is positive definite. Its quadratic form on the coefficients of a polynomial $p$ of degree less than $d$ is $\int_0^1 t^s|p(t)|^2v(t)\,dt$. For complex-valued $v$, cancellations can occur even in a single moment.

We shall use the following zero condition for the determinants in \eqref{E1} and for the shifted moment minors in the proof of Theorem \ref{T2}. If $F$ is bounded and holomorphic on the right half-plane and $F\not\equiv0$, then $\zeta\mapsto F((1+\zeta)/(1-\zeta))$ is bounded, holomorphic and not identically zero on $\D$. Each positive integer zero $k$ of $F$ gives a zero $\zeta_k=(k-1)/(k+1)$ in $\D$. Since $1-|\zeta_k|=2/(k+1)$, the Blaschke condition for the zeros in $\D$ gives
\begin{equation}\label{E8}
 F\not\equiv0\quad\Longrightarrow\quad
 \sum_{\substack{k\ge1\\ F(k)=0}}\frac{1}{k+1}<\infty,
\end{equation}
as in Le's argument \cite[proof of Theorem 3.1]{le}.

\begin{lemma}\label{L1}
If $v\in L^\infty(0,1)$ is nonzero, then each $D_d$ in \eqref{E1} is bounded and holomorphic on $\operatorname{Re}s>0$ and is not identically zero. Its positive integer zeros satisfy
$$
 \sum_{\substack{k\ge 1\\ D_d(k)=0}}\frac1{k+1}<\infty.
$$
\end{lemma}

\begin{proof}
For $\operatorname{Re}s>0$ we have $|M_v(s)|\le\|v\|_\infty/(1+\operatorname{Re}s)$. On each half-plane $\operatorname{Re}s\ge\delta>0$, the differentiated integrand is bounded in modulus by the integrable function $\|v\|_\infty t^\delta|\log t|$. Differentiation under the integral proves that $M_v$ is holomorphic, and \eqref{E1} gives boundedness and holomorphy of each $D_d$. If $D_1=M_v$ vanished identically, then $M_v(k+1)=0$ for every $k\in\N$. The measure $tv(t)\,dt$ would annihilate all polynomials on $[0,1]$, so polynomial density in $C[0,1]$ would force $v=0$ almost everywhere.

Suppose that some $D_d$ vanishes identically. Take the least such $d$ and put $r=d-1\ge1$. To obtain a single recurrence for the moments, we first arrange that the matrices of order $r$ are invertible at all successive shifts. The zeros of $D_r$ are isolated, so for each $k\in\N$ only countably many $x\in(1,2)$ satisfy $D_r(x+k)=0$. Choose $x$ outside the union of these countably many sets and put $a_k=M_v(x+k)$. For every $k\in\N$ the matrix $[a_{k+i+j}]_{i,j=0}^{r-1}$ has determinant $D_r(x+k)\ne0$. With $c_{k,r}=1$ fixed, this matrix determines the remaining coefficients of a unique monic polynomial $p_k(t)=\sum_{j=0}^{r}c_{k,j}t^j$ by
\begin{equation}\label{E2}
 \sum_{j=0}^{r}c_{k,j}a_{k+i+j}=0,\qquad 0\le i<r.
\end{equation}
The larger matrix $[a_{k+i+j}]_{i,j=0}^{r}$ has determinant $D_{r+1}(x+k)=0$, and its first $r$ rows are independent because their first $r$ entries form an invertible block. Its last row is therefore a linear combination of the first $r$. By \eqref{E2}, all $r+1$ rows annihilate the coefficient vector of $p_k$. In particular, rows $1,\ldots,r$ give
$$
 \sum_{j=0}^{r}c_{k,j}a_{(k+1)+i+j}=0,\qquad 0\le i<r.
$$
These are exactly the $r$ equations for $p_{k+1}$. Both polynomials are monic, and the coefficient matrix for the other $r$ coefficients has determinant $D_r(x+k+1)\ne0$. Hence $p_k=p_{k+1}$ for every $k\in\N$. Since the polynomial
determined by \eqref{E2} is unique for each $k$ (the coefficient
matrix is invertible and the leading coefficient is fixed to be $1$),
all the polynomials $p_k$ coincide. We may therefore write their common
value as
\[
 p(t)=\sum_{j=0}^r c_jt^j.
\] Taking $i=0$ in \eqref{E2} and substituting $a_{k+j}=M_v(x+k+j)$ gives
$$
 0=\sum_{j=0}^r c_j M_v(x+k+j)
   =\int_0^1 t^k\bigl(t^xp(t)v(t)\bigr)\,dt,\qquad k\in\N.
$$
The finite complex measure $t^xp(t)v(t)\,dt$ therefore annihilates all polynomials. By polynomial density in $C[0,1]$, this measure is zero. Since $t^x>0$ on $(0,1)$ and $p$ has only finitely many zeros, $v=0$ almost everywhere, a contradiction. Each $D_d$ is consequently not identically zero, and \eqref{E8} gives the asserted bound on its integer zeros.
\end{proof}

\section{The range of a quasihomogeneous Toeplitz operator}

Fix $n\ge1$. The rotation identity defining $E_k$ is preserved under $L^2$ limits, so $E_k$ is closed for every $k\in\mathbb Z$. Let $\Pi_k:A^2_n\to E_k$ be the orthogonal projection. To identify $\Pi_kh$, take the continuous representative of $h$ in \eqref{E7} and write $h_j(z)=\sum_{\ell\ge0}b_{j,\ell}z^\ell$ for its analytic coefficients. The Taylor series converge uniformly on every circle $|z|=r<1$. Termwise integration in the rotation variable therefore gives
\begin{equation}\label{E9}
 (\Pi_k h)(z)
 =\frac1{2\pi}\int_0^{2\pi} h(e^{\mathrm{i}\theta}z)e^{-\mathrm{i}k\theta}\,d\theta
 =\sum_{\substack{0\le j<n\\ k+j\ge0}} b_{j,k+j}\,z^{k+j}\bar z^{\,j}.
\end{equation}
The monomial $z^\ell\bar z^{\,j}$ has frequency $\ell-j$, so the average keeps exactly the terms displayed. The sum belongs to $E_k$. Every $u\in E_k$ has only frequency $k$ on each circle, since its rotation identity holds pointwise for its continuous representative. The difference between $h$ and the displayed sum is orthogonal to $u$ on each circle. Integration against $2r\,dr$ then proves the projection identity in \eqref{E9}.

The formula \eqref{E9} also identifies every angular subspace, including
those with negative frequency. To see why the representation changes
when the frequency is negative, write $k=-q$, where
$1\le q\le n-1$. In \eqref{E9}, the summation index (the power of
$\bar z$) must satisfy
\[
  k+j\ge0
  \quad\Longleftrightarrow\quad
  j\ge q.
\]
Putting $j=q+\ell$, we obtain
\[
 \begin{aligned}
 (\Pi_{-q}h)(z)
 &=\sum_{\ell=0}^{n-q-1}
   b_{q+\ell,\ell}\,z^\ell\bar z^{q+\ell}\\
 &=\bar z^q\sum_{\ell=0}^{n-q-1}
   b_{q+\ell,\ell}|z|^{2\ell}.
 \end{aligned}
\]
Thus every element of $E_{-q}$ is $\bar z^q$ multiplied by a
polynomial in $|z|^2$ of degree at most $n-q-1$. Conversely, each
monomial $\bar z^q|z|^{2\ell}=z^\ell\bar z^{q+\ell}$ with
$0\le\ell\le n-q-1$ is $n$-analytic and has angular frequency
$\ell-(q+\ell)=-q$. Hence these monomials span the whole subspace
$E_{-q}$. Since $n-q=n+k$, we obtain
\begin{equation}\label{E10}
 E_k=
 \begin{cases}
 \displaystyle
 \operatorname{span}\{z^k|z|^{2j}:0\le j<n\},
       & k\ge0,\\[2mm]
 \displaystyle
 \operatorname{span}\{\bar z^{-k}|z|^{2j}:0\le j<n+k\},
       & 1-n\le k<0,\\[2mm]
 \{0\},& k\le -n.
 \end{cases}
\end{equation}
If $k\le-n$, then $j\ge-k\ge n$ is incompatible with
$0\le j<n$ in \eqref{E9}; hence $E_k=\{0\}$.

The monomials in each of the nonzero spaces in \eqref{E10} are linearly
independent. Indeed, for $k\ge0$, a linear relation can be divided by
$z^k$ away from the origin, leaving a polynomial in $|z|^2$ that
vanishes on $(0,1)$. For $1-n\le k<0$, division by $\bar z^{-k}$
gives the same conclusion. Hence
\begin{equation}\label{E11}
 \dim E_k=
 \begin{cases}
 n,&k\ge0,\\
 n+k,&1-n\le k<0,\\
 0,&k\le-n.
 \end{cases}
\end{equation}
In particular, every nonnegative angular subspace has dimension $n$.

The subspaces with distinct angular frequencies are mutually
orthogonal. To see this, let $u\in E_k$ and $v\in E_\ell$. Since
rotations are unitary on $L^2(\D)$, for every $\theta\in\mathbb R$,
\[
 \langle u,v\rangle
 =\langle u(e^{\mathrm{i}\theta}\cdot),
          v(e^{\mathrm{i}\theta}\cdot)\rangle
 =e^{\mathrm{i}(k-\ell)\theta}\langle u,v\rangle.
\]
If $k\ne\ell$, we may choose $\theta$ for which
$e^{\mathrm{i}(k-\ell)\theta}\ne1$, and therefore
$\langle u,v\rangle=0$.

Finally, the angular subspaces span the whole space. Indeed, for
$h\in A^2_n$, formula \eqref{E9} gives its angular Fourier coefficients
$\Pi_kh$, and the expansion \eqref{E7} shows that no frequencies below
$1-n$ occur. For almost every fixed $r\in(0,1)$, Parseval's theorem
for the function $\theta\mapsto h(re^{\mathrm{i}\theta})$ gives
\[
 \sum_{k=1-n}^{K}\Pi_kh(re^{\mathrm{i}\theta})
 \longrightarrow h(re^{\mathrm{i}\theta})
 \quad\text{in }L^2\!\left([0,2\pi],\frac{d\theta}{2\pi}\right)
\]
as $K\to\infty$. The squared error is bounded by the angular mean of
$|h(re^{\mathrm{i}\theta})|^2$, which is integrable against $2r\,dr$.
Dominated convergence therefore yields convergence in $L^2(\D)$.
Combining this completeness with the mutual orthogonality proves the
Hilbert direct-sum decomposition
\begin{equation}\label{E12}
 \boxed{
 A^2_n=\bigoplus_{k=1-n}^{\infty}E_k.
 }
\end{equation}
Thus the negative-frequency subspaces are finite-dimensional, while
all nonnegative-frequency subspaces have the common dimension $n$.

\begin{proposition}\label{P1}
Let $g\in L^\infty(\D)$ be a nonzero quasihomogeneous symbol of degree $m\in\mathbb Z$. There is a set $S\subset\N$ with $\sum_{\ell\in S}(\ell+1)^{-1}<\infty$ such that, for every $\ell\in\N\setminus S$, the index $\ell-m$ is nonnegative and $T_g$ maps $E_{\ell-m}$ bijectively onto $E_\ell$.
\end{proposition}

\begin{proof}
Write $g(re^{\mathrm{i}\theta})=e^{\mathrm{i}m\theta}\varphi(r)$ and put $u(t)=\varphi(\sqrt t)$ for $0<t<1$. Rotations are unitary on $L^2(\D)$ and preserve $A^2_n$, so they commute with $P$. Multiplication by $g$ shifts angular frequency by $m$, and hence $T_g$ maps $E_k$ into $E_{k+m}$ whenever $k,k+m\ge0$.

Index the restrictions by their output degree $\ell$. Put $m_{+}=\max(0,m)$ and write $\ell=m_{+}+a$ with $a\ge1$ an integer. Then $k=\ell-m$ is nonnegative and $(k+\ell)/2=a+|m|/2$. Set $v(t)=t^{|m|/2}u(t)$ for $0<t<1$. For $0\le i,j<n$, the vector $z^\ell|z|^{2i}$ belongs to $E_\ell$, so $P$ drops out when we pair $T_g(z^k|z|^{2j})$ with this vector. The angular factors cancel because $k+m=\ell$. For normalized area measure, the remaining radial integral has measure $2r\,dr$, and the substitution $t=r^2$ gives
\begin{equation}\label{E3}
 \big\langle T_g(z^k|z|^{2j}),z^\ell|z|^{2i}\big\rangle
 =\int_0^1 u(t)t^{(k+\ell)/2+i+j}\,dt
 =M_v(a+i+j).
\end{equation}

For $h=\sum_{j=0}^{n-1}c_j z^k|z|^{2j}$ the image $T_gh$ lies in $E_\ell$. It vanishes precisely when it is orthogonal to each of the basis vectors of $E_\ell$. By \eqref{E3} these conditions are
$$
 \sum_{j=0}^{n-1}M_v(a+i+j)c_j=0,\qquad 0\le i<n.
$$
The determinant of the pairing matrix is $D_n(a)$ by \eqref{E1}. If $D_n(a)\ne0$, this system has only the zero solution. The restriction $T_g|_{E_k}$ is therefore injective. Since both spaces have dimension $n$, it maps $E_k$ onto $E_\ell$.

It remains to specify the exceptional set of output degrees. The function
$v$ is bounded and nonzero, since $g$ is nonzero and
$t^{|m|/2}>0$ on $(0,1)$. Recall that $m_{+}=\max\{0,m\}$ and define
\begin{equation}\label{E4}
 S
 =\underbrace{\{0,1,\ldots,m_{+}\}}_{\text{initial output degrees}}
 \,\cup\,
 \underbrace{\{m_{+}+a:\ a\in\mathbb N,\ a\ge1,\ D_n(a)=0\}}_
 {\text{zeros of the moment determinant}}.
\end{equation}
The first set removes the finitely many low output degrees: for
$\ell\notin\{0,\ldots,m_{+}\}$, writing $\ell=m_{+}+a$ gives $a\ge1$
and $\ell-m\ge0$, so the input and output angular subspaces in
\eqref{E3} have nonnegative indices and the Mellin parameter $a$
lies in the half-plane where $D_n$ is defined. The second set removes
exactly those remaining output degrees for which the pairing matrix
in \eqref{E3} is singular, namely $D_n(a)=0$. Thus, if
$\ell\notin S$, then $D_n(a)\ne0$ and the map
$T_g:E_{\ell-m}\to E_\ell$ is bijective.

Finally, the first set in \eqref{E4} is finite. For the second set,
\[
 \frac{1}{m_{+}+a+1}\le\frac{1}{a+1},
\]
and Lemma~\ref{L1} with $d=n$ gives
\[
 \sum_{\substack{a\ge1\\D_n(a)=0}}\frac{1}{a+1}<\infty.
\]
Consequently,
\[
 \sum_{\ell\in S}\frac{1}{\ell+1}<\infty,
\]
as required.
\end{proof}

Let $g$ be as in Proposition \ref{P1} and $S$ its exceptional set. For every $\ell\in\N\setminus S$, the range of $T_g$ contains $E_\ell$ and hence the analytic monomial $z^\ell$. These monomials span the polynomial space on which we shall apply Le's finite rank theorem.

\begin{theorem}\label{T1}
Let $n\ge1$ and $f,g\in L^\infty(\D)$. Suppose that at least one of $f$ and $g$ is quasihomogeneous. Then $T_fT_g$ has finite rank on $A^2_n$ if and only if one of the symbols vanishes almost everywhere.
\end{theorem}

\begin{proof}
If a symbol vanishes almost everywhere, the corresponding operator is zero. For the converse suppose that $T_fT_g$ has finite rank. For a bounded symbol $u$ and $h,v\in A^2_n$, orthogonality of $P$ gives $\langle T_u h,v\rangle=\langle uh,v\rangle=\langle h,T_{\bar u}v\rangle$. Hence $(T_fT_g)^*=T_{\bar g}T_{\bar f}$ has the same rank. Since conjugation changes degree $m$ to $-m$, passing to the adjoint if necessary puts the quasihomogeneous symbol on the right. Suppose $g$ is nonzero and choose $S$ as in Proposition \ref{P1}.

Taking finite linear combinations of the monomials in the range of $T_g$ gives
$$
 \mathcal N=\spanof\{z^\ell:\ell\in\N\setminus S\}\subseteq\ran T_g .
$$
In particular,
\[
 \dim T_f(\mathcal N)
 \leq \dim\ran(T_fT_g)<\infty.
\]
Let $\mathcal N^*=\{\bar q:q\in\mathcal N\}$, and define the moment
operator
\[
 \mathcal B_f:\mathcal N\longrightarrow(\mathcal N^*)',
 \qquad
 (\mathcal B_f p)(\bar q)
 =\int_\D p(z)\overline{q(z)}f(z)\,dA(z).
\]
Since $q\in\mathcal N$ is an analytic polynomial, $Pq=q$, and hence
\[
 (\mathcal B_f p)(\bar q)
 =\langle T_fp,q\rangle,
 \qquad p,q\in\mathcal N.
\]
Now define
\[
 \Lambda:T_f(\mathcal N)\longrightarrow(\mathcal N^*)',
 \qquad
 \bigl(\Lambda u\bigr)(\bar q)=\langle u,q\rangle,
 \quad u\in T_f(\mathcal N),\ q\in\mathcal N.
\]
Then $\Lambda$ is well-defined and
\[
 \boxed{\mathcal B_f
 =\Lambda\circ\bigl(T_f|_{\mathcal N}\bigr).}
\]
Consequently,
\[
 \operatorname{rank}\mathcal B_f
 \leq\operatorname{rank}\bigl(T_f|_{\mathcal N}\bigr)
 =\dim T_f(\mathcal N)
 <\infty.
\]
Thus the moment form of the measure $f\,dA$ restricted to
$\mathcal N$ has finite rank. Extend $f\,dA$ by zero to a finite
complex regular Borel measure on $\C$ supported in $\overline{\D}$.
The omitted degrees form the set $S$ from Proposition \ref{P1}, and
\[
 \sum_{\ell\in S}\frac1{\ell+1}<\infty.
\]
Le's theorem \cite[Theorem 3.1]{le} therefore implies that this
measure is supported on a finite set. Since it is absolutely
continuous with respect to planar Lebesgue measure, it must be the
zero measure. Hence $f=0$ almost everywhere on $\D$.
\end{proof}

\section{Symbols with a finite angular Fourier expansion}

In Theorem \ref{T1}, Proposition \ref{P1} supplied individual monomials in the range of a Toeplitz operator with a single angular frequency. With several frequencies, we shall instead use the equations relating the components $\Pi_k h$ from \eqref{E9}. The orthogonal decomposition \eqref{E12} ensures that every $h\in A^2_n$ is the $L^2$-limit of its angular partial sums.

\begin{proof}[Proof of Theorem \ref{T2}]
If either symbol vanishes, then $T_fT_g=0$. Conversely, suppose that the product has finite rank. Since $(T_fT_g)^*=T_{\bar g}T_{\bar f}$ and complex conjugation preserves finite angular Fourier expansions, we may assume that $f$ has such an expansion. It suffices to prove that $g=0$ when $f$ is nonzero. If $f$ has only one nonzero Fourier coefficient, this follows from Theorem \ref{T1}. Let $L<U$ be the smallest and largest indices for which the angular Fourier coefficient of $f$ is nonzero, and put $W=U-L$. By uniqueness of the angular Fourier coefficients on almost every circle, we have
$$
 f(re^{\mathrm{i}\theta})=\sum_{m=L}^{U}e^{\mathrm{i}m\theta}f_m(r)
 \qquad\text{almost everywhere on }\D.
$$
For integers $r,s$ let
\[
 A_{r,s}=\Pi_rT_f|_{E_s}:E_s\longrightarrow E_r.
\]
Each term of degree $m$ in $f$ sends frequency $s$ to $s+m$
under multiplication, and $P$ preserves this frequency. Hence
$A_{r,s}=0$ unless $L\le r-s\le U$. At output degree $k+L$, only the lowest term $\psi(re^{\mathrm{i}\theta})=e^{\mathrm{i}L\theta}f_L(r)$ contributes from $E_k$. In particular, $A_{k+L,k}=T_\psi|_{E_k}$ whenever $k,k+L\ge0$.

Since $|f_L(r)|\le\|f\|_\infty$ almost everywhere and $f_L$ is nonzero, Proposition \ref{P1} applies to $\psi$. Let $S$ be the exceptional set of output degrees. To index by the input degree $k$, put $S_L=\{k\in\N:k+L<0\text{ or }k+L\in S\}$. For $k\in\N\setminus S_L$, the proposition at output degree $\ell=k+L$ gives bijectivity on $E_{\ell-L}=E_k$. Only finitely many $k\in\N$ satisfy $k+L<0$, and $(k+1)^{-1}$ is comparable to $(k+L+1)^{-1}$ for all sufficiently large $k$. We have proved
\begin{equation}\label{E4}
 \sum_{k\in S_L}\frac1{k+1}<\infty,\qquad
 A_{k+L,k}:E_k\longrightarrow E_{k+L}\ \text{is bijective for }k\in\N\setminus S_L.
\end{equation}

Put $C=T_fT_g$ and $R=\operatorname{rank}C$. To determine the $k$th component of $T_gw$ from earlier ones, take output degree $k+L$ in $Cw$. Indeed, an input frequency $q$ can contribute only if $L\le k+L-q\le U$, or equivalently $k-W\le q\le k$. Applying the bounded map $\Pi_{k+L}T_f$ to the angular expansion of $T_gw$, for $w\in A^2_n$, gives
\begin{equation}\label{E5}
 \Pi_{k+L}Cw=\sum_{\sigma=0}^{W} A_{k+L,k-\sigma}\Pi_{k-\sigma}T_gw,
 \qquad k\ge W,\quad k+L\ge0.
\end{equation}
If $Cw=0$, then \eqref{E5} gives
\[
 A_{k+L,k}\Pi_kT_gw
 =-\sum_{\sigma=1}^{W}
 A_{k+L,k-\sigma}\Pi_{k-\sigma}T_gw.
\]
For $k\notin S_L$, the operator $A_{k+L,k}$ is invertible by
\eqref{E4}, and hence
\begin{equation}\label{E6}
 \Pi_kT_gw
 =-A_{k+L,k}^{-1}
 \sum_{\sigma=1}^{W}
 A_{k+L,k-\sigma}\Pi_{k-\sigma}T_gw.
\end{equation}
Thus the $k$th component is determined by the preceding $W$
components. In particular,
\[
 \bigl(\Pi_{k-W}T_gw=\cdots=\Pi_{k-1}T_gw=0\bigr)
 \quad\Longrightarrow\quad
 \Pi_kT_gw=0.
\]
Starting with the $W$ initial zero components indexed by
$I_N=\{N+a-W,\ldots,N+a-1\}$, induction in \eqref{E6} yields
\[
 \Pi_kT_gw=0,\qquad N+a\le k\le N+b,
\]
provided $Cw=0$ and $[N+a,N+b]\cap S_L=\varnothing$.

To apply Theorem~\ref{TLe} with $\mathcal S=\varnothing$ to $g\,dA$, we shall bound the rank of its polynomial moment form. Write
$$
 G_{r,s}=\langle T_g z^s,z^r\rangle
        =\int_\D z^s\bar z^{\,r}g(z)\,dA(z),\qquad r,s\in\N,
$$
where $Pz^r=z^r$. Starting the recurrence requires $Cw=0$ and the vanishing of $W$ consecutive components of $T_gw$. At nonnegative degrees these requirements impose at most $R+nW$ scalar conditions. Set $d=R+nW+1$. We prove that every minor of order $d$ of $[G_{r,s}]_{r,s\in\N}$ vanishes. Fix distinct row degrees $\alpha_1,\ldots,\alpha_d$ and distinct column degrees $\beta_1,\ldots,\beta_d$ for such a minor, and put $a=\min_i\alpha_i$ and $b=\max_i\alpha_i$.

Shift both lists of degrees by a positive integer $N$. For the recurrence to reach all the shifted row degrees, take
$$
 \mathcal G=\{N\in\N:N\ge1,\quad N+a\ge\max\{W,-L\},\quad
              [N+a,N+b]\cap S_L=\varnothing\},
$$
where the lower bound on $N+a$ ensures that $k-W$ and $k+L$ are nonnegative throughout the interval. Except for finitely many small $N$, each excluded shift has $N+\tau\in S_L$ for some integer $\tau$ with $a\le\tau\le b$. For each such $\tau$ we have
$$
 \sum_{\substack{N\ge1\\N+\tau\in S_L}}\frac1{N+1}
 \le(\tau+1)\sum_{k\in S_L}\frac1{k+1}<\infty,
$$
by \eqref{E4} and $N+\tau+1\le(\tau+1)(N+1)$. There are only finitely many translates to exclude. Since the harmonic series diverges, $\sum_{N\in\mathcal G}(N+1)^{-1}=\infty$.

Fix $N\in\mathcal G$ and put $I_N=\{N+a-W,\ldots,N+a-1\}$, the $W$ indices preceding the interval of the recurrence. The distinct monomials $z^{N+\beta_1},\ldots,z^{N+\beta_d}$ span a space $X_N$ of dimension $d$. On this space consider the linear map
$$
 X_N\longrightarrow \ran C\oplus\bigoplus_{q\in I_N}E_q,\qquad
 w\longmapsto \big(Cw,(\Pi_qT_gw)_{q\in I_N}\big).
$$
Each $q\in I_N$ is nonnegative, so the target has dimension $R+nW=d-1$. By rank-nullity the map has a nonzero kernel vector $w=\sum_{j=1}^d c_jz^{N+\beta_j}$. For this $w$ we have $Cw=0$ and $\Pi_qT_gw=0$ for $q\in I_N$. These are the preceding $W$ components at $k=N+a$. The recurrence now gives $\Pi_{N+a}T_gw=0$. At each following index the preceding $W$ components have already vanished, and every $k$ through $N+b$ lies outside $S_L$. Induction using \eqref{E4} and \eqref{E5} yields
$$
 \Pi_kT_gw=0,\qquad N+a\le k\le N+b.
$$

For each $i$, the monomial $z^{N+\alpha_i}$ lies in $E_{N+\alpha_i}$. Its pairing with $T_gw$ therefore depends only on the vanishing component $\Pi_{N+\alpha_i}T_gw$. Expanding $w$ gives
$$
 0=\langle T_gw,z^{N+\alpha_i}\rangle
   =\sum_{j=1}^d G_{N+\alpha_i,N+\beta_j}c_j,\qquad 1\le i\le d.
$$
The nonzero coefficient vector $(c_j)_{j=1}^d$ satisfies all $d$ equations. It may vary with $N$, but the shifted matrix is singular for every $N\in\mathcal G$. Since $z^{N+\beta_j}\bar z^{\,N+\alpha_i}=|z|^{2N}z^{\beta_j}\bar z^{\,\alpha_i}$, this says
\begin{equation}\label{E6}
 \det\left[\int_\D |z|^{2N}z^{\beta_j}\bar z^{\,\alpha_i}g(z)\,dA(z)\right]_{i,j=1}^d=0,\qquad N\in\mathcal G.
\end{equation}

To recover the original minor, keep the row and column degrees fixed and replace $|z|^{2N}$ in \eqref{E6} by $|z|^{2s}$ for $\operatorname{Re}s>0$, following Le \cite[proof of Theorem 3.1]{le}. Denote the resulting determinant by $F(s)$, with $|z|^{2s}=\exp(2s\log|z|)$ for $z\ne0$ and value zero at the origin. Each entry is bounded by $\|g\|_\infty$, because $dA$ is normalized. On $\operatorname{Re}s\ge\delta>0$ the differentiated integrand is bounded in absolute value by $2\|g\|_\infty |z|^{2\delta}|\log|z||$, which is integrable against $dA$. Differentiation under the integral gives holomorphy of every entry. Thus $F$ is bounded and holomorphic on the right half-plane.

By \eqref{E6}, $F(N)=0$ for all $N\in\mathcal G$. The reciprocal sum over $\mathcal G$ diverges, so the half-plane zero condition \eqref{E8} forces $F\equiv0$. As real $s\downarrow0$, the weight tends to $1$ almost everywhere and is bounded by $1$. Dominated convergence in each entry, followed by continuity of the determinant, gives $\det[G_{\alpha_i,\beta_j}]_{i,j=1}^d=0$.

Let
\[
 \mathcal P=\mathbb C[z],\qquad
 \mathcal B_g:\mathcal P\longrightarrow(\overline{\mathcal P})',
 \qquad
 (\mathcal B_gu)(\bar v)
 =\int_{\D}u(z)\overline{v(z)}g(z)\,dA(z).
\]
For $q\in\N$, set
\[
 \mathbf G_s=(G_{r,s})_{r\in\N}\in\mathbb C^{\N}.
\]
Then, for every $s\in\N$,
\[
 \mathcal B_g(z^s)(\bar z^{\,r})=G_{r,s},
 \qquad r\in\N,
\]
so $\mathbf G_s$ is precisely the coordinate column of
$\mathcal B_g(z^s)$ with respect to the coordinate functionals
$\bar z^{\,r}$.

We have proved that
\[
 \det[G_{\alpha_i,\beta_j}]_{i,j=1}^{d}=0
\]
for every choice of distinct
$\alpha_1,\ldots,\alpha_d\in\N$ and distinct
$\beta_1,\ldots,\beta_d\in\N$. Hence
\[
 \dim\operatorname{span}\{\mathbf G_s:s\in\N\}\le d-1.
 \tag{4.4}
\]
Indeed, otherwise there would exist $d$ linearly independent columns
$\mathbf G_{\beta_1},\ldots,\mathbf G_{\beta_d}$. The coordinate
functionals
\[
 (x_1,\ldots,x_d)\longmapsto
 \sum_{j=1}^{d}G_{r,\beta_j}x_j,\qquad r\in\N,
\]
would then span $(\mathbb C^d)^*$: their common kernel is
$\{0\}$, since the selected columns are linearly independent.
Consequently, one could choose distinct
$\alpha_1,\ldots,\alpha_d\in\N$ for which
$[G_{\alpha_i,\beta_j}]_{i,j=1}^{d}$ is invertible, a
contradiction.

Finally, every $u\in\mathcal P$ has a unique representation
\[
 u=\sum_{s\in F}a_sz^s
\]
with $F\subset\N$ finite, and therefore
\[
 \mathcal B_g(u)
 =\sum_{s\in F}a_s\mathcal B_g(z^s).
\]
Thus
\[
 \operatorname{ran}\mathcal B_g
 =\operatorname{span}\{\mathcal B_g(z^s):s\in\N\},
 \qquad
 \operatorname{rank}\mathcal B_g
 =\dim\operatorname{span}\{\mathbf G_s:s\in\N\}
 \le d-1.
\]
In particular, the finite-rank hypothesis of Theorem~\ref{TLe} with
$\mathcal S=\varnothing$ holds for the measure $d\mu=g\,dA$ (extended by zero outside
$\D$). Hence $\mu$ is supported on a finite set. Since
$\mu\ll dA$, it follows that $\mu=0$, and consequently
\[
 g=0\qquad\text{a.e. on }\D.
\]
\end{proof}

\begin{remark}\label{R:finite-fourier-products}
\textbf{Products of several Toeplitz operators with finite angular
Fourier expansions.}
Theorem~\ref{T2} concerns products of two Toeplitz operators when one
symbol has a finite angular Fourier expansion. It is natural to ask
whether the finite-rank conclusion extends to products with three or
more factors. More precisely, let $N\ge3$ and suppose that each
$f_j\in L^\infty(\D)$ has a finite angular Fourier expansion. Does
\[
 \operatorname{rank}(T_{f_1}T_{f_2}\cdots T_{f_N})<\infty
 \quad\Longrightarrow\quad
 f_j=0\ \text{a.e. on }\D
 \quad\text{for some }j
\]
hold? More generally, does the same conclusion remain valid if only
one of the symbols has a finite angular Fourier expansion and the
other symbols are arbitrary bounded functions? The main difficulty
is to obtain a finite-band recurrence for a product of several block
operators while keeping the exceptional degree set sufficiently
sparse.
\end{remark}

\end{document}